\documentclass[10pt]{amsart}
\usepackage{amssymb}
\usepackage[dvipsnames]{xcolor}
\usepackage{graphicx}
\usepackage{lineno}
\usepackage{caption}
\usepackage{pinlabel}

\usepackage[pdftex,%
letterpaper,%
includehead,%
includefoot,%
nomarginpar,%
lmargin=1in,%
rmargin=1in,%
tmargin=1in,%
bmargin=1in,%
]{geometry}

\usepackage{hyperref}

\usepackage{tikz}
\newcommand{\circled}[1]{\tikz[baseline=(char.base)]{
\node[shape=circle,draw,inner sep=1pt] (char) {#1};}}

\DeclareMathOperator{\sign}{sgn}
\DeclareMathOperator{\rank}{rank}
\DeclareMathOperator{\disc}{disc}

\newcommand{\legg}[2]{\left(\frac{#1}{#2}\right)} 
\allowdisplaybreaks[4]

\AtBeginDocument{%
\def\MR#1{}
}

\newtheorem{theorem}{Theorem}
\newtheorem{lemma}[theorem]{Lemma}

\newtheorem{proposition}[theorem]{Proposition}

\theoremstyle{definition}

\newtheorem{definition}[theorem]{Definition}
\newtheorem{example}[theorem]{Example}

\newtheorem{remark}[theorem]{Remark}

\newcommand*{\Z}{\mathbb{Z}}
\newcommand*{\Q}{\mathbb{Q}}
\newcommand*{\R}{\mathbb{R}}

\newcommand*{\F}{\mathbb{F}}

\newcommand*{\calg}{\mathcal{G}}

\newcommand*{\calc}{\mathcal{C}}

\newcommand*{\calm}{\mathcal{M}}

\newcommand*{\w}{\mathrm{W}}
\newcommand*{\wq}{\w(\Q)}
\newcommand*{\wz}{\w(\Z)}
\newcommand*{\wfp}{\w(\F_p)}

\newcommand*{\Zn}[1]{\Z/#1\Z}

\newcommand*{\Qsq}{\Q^\times/(\Q^\times)^2}

\newcommand*{\Gff}{\calg_F^f}
\newcommand*{\Gk}{\calg(K)}

\newcommand*{\co}{\colon\thinspace}

\newcommand*{\cs}{\mathbin{\#}}

\begin{document}
\title[Goeritz matrices and knot concordance]{Goeritz Matrices and Knot Concordance}

\author{Charles Livingston}
\address{Department of Mathematics, Indiana University, Bloomington, IN 47405}
\email{\href{mailto:livingst@iu.edu}{livingst@iu.edu}}



\begin{abstract}

Gordon and Litherland defined a symmetric integer matrix $\calg_F$ associated to a surface $F \subset S^3$ with boundary a knot $K$.  This matrix generalizes the Goeritz matrix associated to a checkerboard coloring  of a  knot diagram  and also the symmetrized Seifert matrix, $V_K + V_K^{\textsf{T}}$.  Their main result was that $\calg_F$ along with a framing invariant determines the knot signature, $\sigma(K)$, a concordance invariant.
 
 Here we show that $\calg_F^f$, a framed version of $\calg_F$, is itself a concordance invariant when viewed as an element of the rational Witt group $\wq$.   This places the signature result and Goeritz's original application, the definition of knot Minkowski units, into the single context of Witt-class-valued knot concordance invariants. 
 
Simple, fast algorithms are available for computing Minkowski knot invariants.  These are applied to obstruct over 1,000 prime knots of at most 13 crossings from representing two-torsion in the concordance group.  They are also applied to quickly identify nonslice knots among the 3.9 million \textit{plausibly slice} knots found by Dunfield--Gong in their search for 19-crossing slice knots.

\end{abstract}

\maketitle



\section{Introduction}  In 1978, Gordon and Litherland~\cite{MR500905} defined, for each compact  connected spanning surface $F\subset S^3$ with $\partial F=K$, a generalized \textit{Goeritz matrix}, $\calg_F$. This is a symmetric integer matrix with nonzero determinant which is well-defined up to congruence for a given $F$. If $F$ is orientable, then $\calg_F$ is the symmetrized Seifert matrix $V + V^\textsf{T}$. If $F$ is a checkerboard surface built from a planar diagram, then $\calg_F$ is the matrix originally defined by Goeritz~\cite{MR1545364}. The main result of~\cite{MR500905} relates Goeritz matrices to the classical signature of the knot, defined in~\cite{MR0171275,MR143201}:
\begin{equation}
\sigma(K) = \sign(\calg_F) + \frac{e}{2}.
\tag{GL}
\end{equation}
In the formula, $e$ is the normal Euler number of $F$; it is defined to be the linking number of $K$ with a reversed push-off of $K$ into $F$. Notice that the intersection of $F$ with a tubular neighborhood of $K$ is an oriented annulus with one boundary $K$ and the other boundary a push-off, so $e(F)$ is the linking number of the two oriented boundary components.  It is necessarily the case that $e$ is even: the push-off of $K$ can be isotoped in the complement of $K$ to miss the surface $F$, implying that it represents $0 \in H_1(S^3 \setminus K;  \Z/2\Z)$. If $F$ is orientable, then $e = 0$.

The role of Witt class invariants in knot theory, and, in particular, in the study of knot concordance, was systematically developed by Levine~\cite{MR0253348,MR246314}, following work such as~\cite{MR0171275,MR0248854}.
A basic fact is that the class represented by $V + V^\textsf{T}$ in the rational Witt group $\wq$ is an additive knot concordance invariant. Our first goal is an extension of the formula (GL).

\begin{theorem}\label{thm-main1}
Let $K\subset S^3$ be a knot and let $F\subset S^3$ be a connected
spanning surface for $K$. Let $\calg_F$ be a Goeritz matrix defined by
Gordon--Litherland and let $e(F)$ be the normal Euler number of $F$. Define
\[
\calg_F^f
=\mathcal G_F\oplus
\sign(e(F))I_{|e(F)|/2},
\]
where the second summand is empty when $e(F)=0$. Then the class
$[\calg_F^f]\in \w(\mathbb Q)$ is independent of $F$ and therefore defines an invariant $\mathcal G(K)$.
We have $\calg(K_1 \cs K_2) = \calg(K_1) + \calg(K_2)$ and $\calg(K) = 0 $ if $K$ is slice. Hence, $ \mathcal G\colon \mathcal C\longrightarrow \wq$ is a homomorphism,  where $\calc$ denotes the knot concordance group.
\end{theorem}

This result is a simple extension of what appears in~\cite{MR500905}. We note also that Jabuka~\cite{MR4474367} states, in slightly different form, that $[\calg_F ]$ is well-defined as an element in $\wq / \wz$ and is a concordance invariant. Overall, Jabuka's papers~\cite{MR2791566, MR4474367} provide an excellent complementary review of Witt group invariants of knots.

Our perspective in reviewing the structure of $\wq$ will be that of the \textit{Milnor--Scharlau exact sequence}.  A good reference is the book by Milnor and Husemoller~\cite{MR506372}; the books~\cite{MR2104929, MR770063} offer clear alternative perspectives for this sequence:
\[
0 \xrightarrow{\hskip.2in} \w(\Z) \xrightarrow{\hskip.2in} \wq \xrightarrow{\ \oplus \partial_p\ } \oplus_p \w(\F_p) \xrightarrow{\hskip.2in} 0.
\]
The sum is the direct sum taken  over all prime integers $p$,   $\F_p$ denotes the finite field with $p$ elements, and the $\partial_p$ are the \textit{second residue} homomorphisms we will describe later.

The signature function is an  isomorphism $\w(\Z)\cong \Z$.  The signature map $\wq \to \mathbb{Z}$, via the identification $\wz \cong \mathbb{Z}$, induces a left inverse to the inclusion $\wz   \to \wq$, showing that the short exact sequence splits.    Thus, the classification of $\wq$ depends on understanding the groups $\w(\F_p)$ and the homomorphisms $\partial_p$.

We will give a quick elementary proof that if $p\equiv 1 \pmod 4$, then $\w(\F_p) \cong \Z/2\Z \oplus \Z/2\Z$; if $p \equiv 3 \pmod 4$, then $\w(\F_p) \cong \Z/4\Z$; and if $p =2$, then $\w(\F_p) \cong \Z/2\Z$. In all cases there are canonical generators.

The maps $\partial_p$ are given by simple algorithms that depend on little more than Gauss--Jordan-style diagonalization. In fact, a basic algorithm that computes  $\sigma(K)$ and $\det(K)$ also does most of the work of computing the $\partial_p$. To provide a family of examples, we consider the remarkable project~\cite{2025arXiv251221825D} in which Dunfield and Gong sought to identify slice knots among the 352.2 million prime knots with at most 19 crossings. Their initial screening identified roughly 3.9 million \textit{plausibly slice knots}, defined as having trivial signature and satisfying the Fox--Milnor condition on the Alexander polynomial. It took under an hour for software, which is now posted at~\cite{LivingstonGitHubMink}, to compute the Witt class invariant of all 3.9 million of those knots. Details appear in Section~\ref{sec-comps}.

Although the Milnor--Scharlau sequence leads to a complete, computable approach to knot concordance invariants in $\wq$, it might seem mysterious to knot theorists who often think of knot invariants in terms of homomorphisms to better-known groups and rings, such as $\Z$ and $\Z/2\Z$, or to groups related to polynomial rings. To add some clarity, we will describe how the maps $\partial_p$ are related to      the intersection form of the 2-fold cover of $B^4$ branched over $F$ and also to  the linking form on the first homology of the 2-fold cover of $S^3$ branched over $K$.

\subsection*{Minkowski Units}
An alternative perspective on the classification of $\wq$ is provided by this result.

\begin{proposition} A class $[A] \in \wq$ is completely determined by the set of values:  $\sigma(A)$, $ \disc(A)$, and $\{c_p(A)\}_{p \in \textsc{P}}$, where $\textsc{P}$ is the set of odd prime integers.  The set of primes for which $c_p(A)$ is nontrivial  is finite.
\end{proposition}
In this statement, $\disc(A) = (-1)^{\lfloor r/2 \rfloor}\det(A) \in \Qsq$, where $r$ is the rank of $A$. The $c_p$ are \textit{Minkowski units}, which were defined by Goeritz based on Minkowski's work~\cite{Minkowski1890} related to rational quadratic forms.

Minkowski units can also appear to be mysterious. They take values in the set $\{-1, 1\}$. This set is a multiplicative group isomorphic to $\Z/2\Z$, but $c_p$ is not multiplicative; more precisely, for $p\equiv 3 \pmod 4$, the induced function $c_p\circ \calg\co \calc \to \{-1,1\}$, $K \mapsto c_p(\Gk)$, is not a homomorphism. (This is related to the fact that the floor function is not linear on $\Z$.)  From a historical perspective, the appearance of nonadditive invariants is not surprising. Minkowski was concerned with congruences of quadratic forms viewed as individual objects. It was after Goeritz's work that Witt~\cite{Witt1937} laid out the general theory of Witt rings, and it awaited the work of Milnor~\cite{Milnor1970} and Scharlau~\cite{MR770063} to provide the general structure we are relying on.

From a topological perspective, the fact that Goeritz (and Reidemeister~\cite{MR0345089, MR717222}) noted the failure of additivity but did not explore the consequences is also unsurprising: connected sums were not central to knot-theoretic research at the time, and the existence and uniqueness of prime decomposition of knots was not established until Schubert's work~\cite{MR31733}, 16 years after Goeritz's work. Also, the knot concordance group was not defined until 1957 in the work of Fox and Milnor~\cite{FoxMilnor1957,MR0211392}.   Work of Andrews, Dristy, and 
Murasugi~\cite{AndrewsMink,MR171274,MR175124} identified Minkowski units as knot and link concordance invariants. The role of Witt groups in knot concordance was not fully developed until Levine's work in 1969~\cite{MR0253348,MR246314}.

\subsection*{Outline}
Section~\ref{sec-witt} presents a brief review of the general theory of Witt groups. The proof of Theorem~\ref{thm-main1} is presented in Section~\ref{sec-mainthm1}. In Sections~\ref{sec-ms} and~\ref{sec-wfp} we describe an explicit formula for $\partial_p$ and define an easily computed pair of $\Z/2\Z$-valued functions $(\rho_p, \disc_p)$ that classify $\wfp$. Section~\ref{sec-mink1} defines the Minkowski units and explains how the values of $c_p$ and the discriminant determine the pair $(\rho_p, \disc_p)$. In Section~\ref{sec-primes} we show that the only primes with nonvanishing $\w(\F_p)$ invariants are primes that divide $\det(K)$.

We conclude with Section~\ref{sec-comps}, which summarizes some of the results obtained by applying the methods of this paper to low-crossing-number knots. Two appendices offer alternative perspectives on the material of Sections~\ref{sec-ms}--\ref{sec-primes} for interested readers: Appendix~\ref{sec-link} describes the relationship between our approach, based on the Witt classification of symmetric bilinear forms, and the classification of the Witt group of linking forms on finite abelian groups; Appendix~\ref{sec-padic} discusses the classical $p$-adic perspective on this material. Neither appendix is needed to read the body of the paper. Lastly, Appendix~\ref{sec-bareiss} describes the Bareiss algorithm for diagonalizing symmetric integer matrices, a remarkably fast linear algebra algorithm that can be applied to computing invariants of $\wq$.

\subsection*{AI statement} AI tools, predominantly Claude, were used for editorial assistance, SageMath programming, and mathematical consultation.  The author takes responsibility for all content.

\subsection*{Acknowledgments} I thank Jim Davis for his guidance in learning about Witt groups and their invariants. I also want to acknowledge Slaven Jabuka, whose work~\cite{MR2791566, MR4474367} on Witt class invariants as tools for studying unknotting numbers and concordance crosscap numbers influenced me.


\section{Witt groups}\label{sec-witt}
The invariant $\mathcal G(K)$ of Theorem~\ref{thm-main1} takes its values in a Witt group, so before going further we   recall the parts of that theory that we will need.
We will restrict our discussion to Witt groups $\w(R)$, where $R$ is either $\Z$ or a field. The statements extend to a larger class of commutative rings, but not to all such rings.

Let $\calm(R)$ denote the \textit{set} of invertible symmetric matrices with entries in $R$. The block sum of matrices $A$ and $B$ will be denoted $A \oplus B$, and the $n \times n$ identity matrix will be denoted $I_n$. Recall that two matrices $A$ and $B$ in $\calm(R)$ are called \textit{congruent} if they have the same dimension and there exists an invertible matrix $U$ over $R$ such that $UAU^{\textsf{T}} = B$. A matrix $A$ is called \textit{metabolic} if it has even rank $r$ and is congruent to a block matrix of the form
\[
\begin{pmatrix}
0 & C \\
C^{\textsf{T}} & D
\end{pmatrix},
\]
where the upper-left zero block is of size $r/2 \times r/2$.

There is an equivalence relation on $\calm(R)$: $A \sim B$ if $A \oplus -B$ is metabolic. For the rings under consideration, $A \sim B$ if and only if there exist metabolic matrices $M_1$ and $M_2$ such that $A \oplus M_1$ is congruent to $B \oplus M_2$.

\begin{theorem}
The set of equivalence classes $\calm(R)/{\sim}$ forms an abelian group $\w(R)$ under the operation induced by the block sum. The inverse of a class $[A]$ is $[-A]$; if $A$ is metabolic, then $[A]$ is the identity element in $\w(R)$. Congruent matrices represent the same class in $\w(R)$.
\end{theorem}

\subsection*{Elementary Operations}
The elementary row and column operations on a matrix $A \in \calm(R)$ are defined as follows:
\begin{enumerate}
\item Swap row $i$ with row $j$, and then swap column $i$ and column $j$.
\item Add $r$ times row $i$ to row $j$, and then add $r$ times column $i$ to column $j$.
\item Multiply row $i$ by a unit $r \in R$, and then multiply column $i$ by $r$.
\end{enumerate}
The following result is a simple exercise in matrix manipulation.

\begin{theorem}
For the rings under consideration, the elementary operations generate all congruences. If $R$ is a field of characteristic other than $2$, then any element in $\calm(R)$ is congruent to a diagonal matrix.
\end{theorem}

\subsection*{Basic Invariants}
There are three fundamental invariants of Witt groups.
\begin{itemize}
\item \textit{Rank.} For a class $[A]$, the rank of $A$ modulo 2 is a Witt class invariant that we denote $\rank([A]) $.
\item \textit{Discriminant.} $\disc([A]) = (-1)^{\lfloor r/2\rfloor} \det(A) \in R^\times /(R^\times)^2$, where $r$ is the rank of $A$. This is well-defined on the Witt group but is not a homomorphism; it is a homomorphism on the subgroup of $\w(R)$ consisting of elements represented by even-dimensional matrices. The reader can check:
\begin{itemize}
\item $\disc(A\oplus B)
=(-1)^{\rank(A)\rank(B)}
\disc(A)\disc(B).$
\item If $R = \R$, then $R^\times /(R^\times)^2 \cong \Z/2\Z$.
\item If $R = \F_p$, $p$ odd, then $R^\times /(R^\times)^2 \cong \Z/2\Z$. (If $u$ is a nonsquare in $\F_p$, then every nonzero element is congruent modulo squares to either $1 $ or $u$.)
\item If $R = \Q$, then $R^\times /(R^\times)^2 \cong (\Z/2\Z)^\infty$ with isomorphism given by the exponents modulo 2 of the prime factors and the sign.
\end{itemize}
\item \textit{Signature.} If $R = \R, \Q, \text{\ or\ } \Z$, one has the signature, which we denote $\sigma([A]) \in \Z$.
\end{itemize}

\section{The general framed Goeritz matrix}\label{sec-mainthm1} In this section we prove Theorem~\ref{thm-main1}. Gordon and Litherland gave essentially three proofs of their signature result. One of their approaches depended on their result that any two bounding surfaces for $K$ satisfy a form of stable equivalence. (This approach is used in~\cite{MR4474367} to show that $\calg_F(K)$ is well-defined in $\wq /\wz$.) The proof here builds on one of their other proofs which is more four-dimensional in nature.

The proof has two parts. We first show that $[\calg_F^f]$ is unchanged under a local stabilization move that alters $F$ by a single twisted band; since this move can be used to change $e(F)$ by $\pm 2$, it lets us restrict attention to surfaces with $e(F) = 0$. We then compare any two surfaces with $e(F) = 0$ (which we call \textit{$0$-framed}) directly, using the intersection forms of their associated branched double covers of $B^4$ together with a G-signature and bordism argument.

Let $F$ be a surface whose boundary is $K$. Stabilize $F$ by adding a local nonorientable band consisting of a single left or right twist to form a surface $F'$. We have
$\calg_{F'}
=
\calg_F\oplus (\delta)$,
where $\delta = \pm 1$ is determined by the direction of the twist.  This is essentially a \textit{1-handle move} in~\cite{MR500905}.

We have $\calg_{F'}^f = \calg_{F'} \oplus \pm I_m = \calg_F \oplus (\delta) \oplus \pm I_m$ for some $m$. In  particular, in  the Witt group, $[\calg_F^f] = [\calg_F \oplus \pm I_n]$ for some $n$. Thus, the difference $[\calg_{F'}^f] - [\calg_F^f]$ is represented by a diagonal matrix with entries all $\pm 1$.

The signatures of $[\calg_{F'}^f]$ and $ [\calg_F^f]$ are equal to $\sigma(K)$, so the signature of the difference is 0. It follows that the numbers of $+1$ and $-1$ entries are equal, so $[\calg_{F'}^f] - [\calg_F^f] = 0$.

Adding the twisted band changes the normal Euler number $e$ by $\pm 2$. Thus, we can restrict our attention to surfaces $F$ having $e = 0$ and refer to such surfaces as \textit{0-framed}.

Suppose that $F_1$ and $F_2$ are such 0-framed surfaces having boundary $K$. According to~\cite{MR500905}, $\calg_{F_i}$ represents the intersection form on $H_2(X^4(F_i);\Q)$, where $X^4(F_i)$ is the 2-fold cover of $B^4$ branched over a pushed-in copy of $F_i$. The union $Y^4 = X^4(F_1) \cup_{M^3(K)} -X^4(F_2)$ has intersection form $\calg_{F_1} \oplus -\calg_{F_2}$. (This uses the fact that, for $i = 1$ or $2$, one has $\partial(X^4(F_i)) = M^3(K)$, the 2-fold cover of $S^3$ branched over $K$; $M^3(K)$ is a rational homology sphere.)

It remains to prove that the intersection form of $Y^4$ is Witt trivial. The G-signature argument presented in~\cite[Theorem 2]{MR500905} implies that the signature $\sigma(Y^4) = 0$. Recall that the 4-dimensional oriented bordism group $\Omega_4^{\textrm{SO}} \cong \Z$, with the isomorphism given by the signature (see~\cite[Chapter 17]{MR0440554}). Thus,  there is a compact oriented 5-manifold $W^5$ with  $Y^4 = \partial W^5$. A standard duality argument implies that $A = \ker\big(H_2(Y^4;\Q) \to H_2(W^5;\Q)\big)$ satisfies $A = A^\perp$ with respect to the intersection form on $Y^4$, so $A$ is a metabolizer of the form.  More formally, $A$ has half the dimension of \(H_2(Y^4;\mathbb Q)\) and equals its annihilator. This follows from the long exact sequence of \((W^5,Y^4)\) and Poincar\'e--Lefschetz duality.

We now have that the Witt class $[\Gff] \in \wq$ is independent of the choice of $F$. Consider oriented surfaces $S_1$ and $S_2$, with boundaries $K_1$ and $K_2$. The boundary connected sum $F = S_1 \cup_\partial S_2$ has boundary $K_1 \cs K_2$ and $\calg_F = \calg_{S_1} \oplus \calg_{S_2}$. This implies the additivity of the function $K \mapsto [\Gff]$. Finally, concordance invariance follows from the fact that, for a slice knot and for $F$ orientable, the form $\calg_F$ is Witt trivial; this is implicit in~\cite{MR0171275} and is fully described in~\cite{MR246314}.  If $K_0$ and $K_1$ are concordant, then $K_0\cs -K_1$ is slice (where $-K_1$ denotes the mirror image reversed), so additivity gives  $\mathcal G(K_0)=\mathcal G(K_1)$.


\section{Structure of $\wq$}\label{sec-ms} Here we provide details of the Milnor--Scharlau sequence:
\[
0 \xrightarrow{\hskip.2in} \w(\Z) \xrightarrow{\hskip.2in} \wq \xrightarrow{\ \oplus \partial_p\ } \oplus_p \w(\F_p) \xrightarrow{\hskip.2in} 0.
\]

\subsection{$\w(\Z)$} Given a symmetric integer matrix with determinant $\pm1$, adding a pair of diagonal elements $1$ and $-1$ results in a Witt-equivalent form that has some odd diagonal elements and is indefinite. Such a form can be diagonalized so that it has diagonal entries all $\pm 1$ (see~\cite[II.4.3]{MR506372} concerning the classification of odd indefinite forms). This quickly leads to a proof that the signature provides an isomorphism $\w(\Z) \cong \Z$.

\subsection{$\w(\Z) \to \wq$ splits} The signature function on $\wq$ provides a splitting. Given this and the existence of the short exact sequence, a standard algebraic exercise implies the map $\oplus \partial_p$ also splits and
\[ \wq \cong \Z \oplus \bigoplus_p \w(\F_p) .\]

\subsection{The homomorphisms $\partial_p \co \wq \to \w(\F_p)$} These homomorphisms are defined by a simple algorithm. The source~\cite{MR506372} gives a proof that these maps, called \textit{second residues}, do not depend on the choices made in applying the algorithm. In Appendix~\ref{sec-link} we relate them to linking forms associated to 3-manifolds, which might be more familiar to topologists. Here is the algorithm for determining $\partial_p([A])$.
\begin{enumerate}
\item Diagonalize $A$ over the rationals.
\item By multiplying diagonal elements by squares of rationals, arrange that the diagonal entries are square-free integers.
\item Remove all diagonal entries that are not divisible by $p$ and divide the remaining entries by $p$.
\item View the entries as nonzero elements of $\F_p$ and the diagonal matrix as representing a class in $\w(\F_p)$.
\end{enumerate}   In Appendix~\ref{sec-link} we will observe that $\partial_p(\calg(K))$ is also a representative of the Witt class of the $p$--primary part of the linking form on $H_1(M^3(K))$ via d\'evissage.
\begin{example}The knot $7_4$ has Seifert matrix
\[
V = \begin{pmatrix} -2 & 0 \\ -1 & -2 \end{pmatrix}.
\]
Its symmetrization is
\[
V + V^\textsf{T} = \begin{pmatrix} -4 & -1 \\ -1 & -4 \end{pmatrix}.
\]
The steps of the algorithm are:
\[
\begin{pmatrix} -4 & -1 \\ -1 & -4 \end{pmatrix}
\ \longrightarrow\
\begin{pmatrix} -4 & 0 \\ 0 & -15/4 \end{pmatrix}
\ \longrightarrow\
\begin{pmatrix} -1 & 0 \\ 0 & -15 \end{pmatrix}.
\]
Thus for $K = 7_4$,
\[
\partial_3(\calg(K)) = \big[\begin{pmatrix} -5 \end{pmatrix} \big] =\big[\begin{pmatrix} 1 \end{pmatrix} \big]\in \w(\F_3),
\qquad
\partial_5(\calg(K)) = \big[\begin{pmatrix} -3 \end{pmatrix} \big] = \big[\begin{pmatrix} 2 \end{pmatrix} \big]\in \w(\F_5).
\]
Note that $\disc(\partial_3(\calg(K)))$ is trivial, since $1$ is a square modulo 3, and $\disc(\partial_5(\calg(K)))$ is nontrivial, since $2$ is not a square modulo 5.
Both forms have rank $1 \in \Z/2\Z$.
\end{example}

\section{Details about $\w(\F_p)$}\label{sec-wfp} The following case-by-case computations are the last ingredients needed for the classification of $\wq$ in Section~\ref{sec-mink1}.   We split the analysis into the cases $p=2$, $p \equiv 1 \pmod 4$, and $p \equiv 3 \pmod 4$. Throughout, we write $\left< d_1, \ldots, d_k\right>$ for the $k\times k$ diagonal matrix with diagonal entries $d_1, \ldots, d_k$; in particular, $\left< d \right>$ denotes the $1\times 1$ matrix $(d)$.

\subsection{The case of $p = 2$.} If $p = 2$, it is simple to show that $\w(\F_p) \cong \Z/2\Z$. If any diagonal element is 0, one can split off a 2-dimensional metabolic summand. If any diagonal element is $1$, then a 1-dimensional summand splits off. Thus, any form is Witt equivalent to a diagonal form (with all diagonal entries 1). Finally, the 2-dimensional diagonal form has a metabolic vector $(1,1)$.

\subsection{The case of $p \equiv 1 \pmod 4$: $\w(\F_p) \cong \Z/2\Z \oplus \Z/2\Z$.} Let $u \in \F_p$ be a fixed element that is not a square. The Witt group is generated additively by the forms $\left<1\right>$ and $\left<u\right>$. We have the following elementary result.
\begin{lemma} If $p \equiv 1 \pmod 4$, then $-1$ is a square modulo $p$.
\end{lemma}
\begin{proof} The multiplicative group $\F_p^\times$ is of order $p - 1 \equiv 0 \pmod 4$ and is cyclic. Thus, there is an element $x$ of order exactly $4$. Then $x^2$ is of order 2, and thus must be $-1$ (since a solution $z$ to $z^2 - 1 = 0$ satisfies $(z-1)(z+1) = 0$, forcing $z = \pm 1$, and $x^2 = 1$ is impossible since $x$ has order exactly 4). Thus, $x^2 = -1$.
\end{proof}

It follows that both $\left<1\right>$ and $\left<u\right>$ represent elements of order 2 in $\w(\F_p)$. It remains to show that $[\left<1\right>] \ne [\left<u\right>]$, which is equivalent to showing that the diagonal form $\left< 1, -u \right>$ is not Witt trivial; if it were trivial, then  $u$ would be a square.

\subsection{The case of $p \equiv 3 \pmod 4$: $\w(\F_p) \cong \Z/4\Z$.}

\begin{lemma}\label{lem-neg1-nonsquare} If $p \equiv 3 \pmod 4$, then $-1$ is not a square modulo $p$.
\end{lemma}
\begin{proof} The multiplicative group $\F_p^\times$ has order $p - 1 \equiv 2 \pmod 4$, so it is cyclic of order not divisible by $4$ and hence has no element of order $4$. If $-1$ were a square, say $-1 = v^2$, then $v^2$ would have order $2$ and $v$ would have order exactly $4$, a contradiction. Thus, $-1$ is not a square.
\end{proof}

It follows that $-u$ is a square, since $\F_p^\times/ (\F_p^\times)^2$ is a group of order 2 in which both $-1$ and $u$ represent the nontrivial element. This implies that $\left< 1, u\right>$ has a metabolizer, so that $[\left<1\right>] = -[\left<u\right>]$, and hence $\w(\F_p)$ is generated by $[\left<1\right>]$. Moreover, $[\left<1\right>]$ is not of order 2: a metabolizer for the form $\left< 1,1\right>$ would include an element $(1,x)$ for some $x$ with $1^2+x^2 \equiv 0\pmod p$, forcing $-1$ to be a square, contrary to Lemma~\ref{lem-neg1-nonsquare}.

\begin{lemma} For $p \equiv 3 \pmod 4$, there exist $x$ and $y$ such that $x^2 + y^2 + 1 \equiv 0 \pmod p$.
\end{lemma}
\begin{proof}

On $\F_p$, $x\mapsto x^2$ takes $(p+1)/2$ values and $y \mapsto -1-y^2$ takes $(p+1)/2$ values; we have $(p+1)/2 + (p+1)/2 > p$, so they share a value. 
\end{proof}

Now we see that the form $\left<1,1,1,1\right>$ has a metabolizer generated by $(1,0, x, y)$ and $(0,1, -y, x)$. Hence, $[\left<1\right>]$ is of order exactly 4.

\subsection{Classifying invariants of $\w(\F_p)$.}
There are two invariants that classify the group $\w(\F_p)$, as we now describe.

First, there is the rank modulo 2, which we write as $\rho_p \co \w(\F_p) \to \Z/2\Z$. This is a homomorphism.

Second, there is the discriminant: $\disc_p([A]) = (-1)^{\lfloor r/2 \rfloor} \det(A) \in \F_p^\times / (\F_p^\times)^2$. If $p \ne 2$, then
$\F_p^\times / (\F_p^\times)^2 \cong \Z/2\Z$, which we view as the multiplicative group $\{-1,1\}$; the nontrivial element can be represented by any nonsquare $u$. (In the case of $p \equiv 3 \pmod 4$, we could take $u = -1$.)

\begin{theorem} \label{thmbiject} For $p \ne 2$ and for a class $[A] \in \w(\F_p)$, $[A] = 0$ if and only if $\rho_p([A]) = 0 \in \Z/2\Z$ and $\disc_p([A]) = 1 \in \{-1, 1\}$.  Moreover, the function $[A] \mapsto (\rho_p([A]), \disc_p([A]))$ is a bijection from $\w(\F_p)$ to a four-element set.
\end{theorem}

\begin{proof} Many simple proofs are available. An explicit calculation for each nontrivial element of $\w(\F_p)$ is informative.

For $p \equiv 1 \pmod 4$, a metabolic matrix $A$ has $ (\rho_p(A), \disc_p(A)) = (0,1)$. Otherwise:
\[
(\rho_p(\langle 1\rangle), \disc_p(\langle 1\rangle)) = (1, 1), \qquad
(\rho_p(\langle u\rangle), \disc_p(\langle u\rangle)) = (1, u), \qquad
(\rho_p(\langle 1, u\rangle), \disc_p(\langle 1, u\rangle)) = (0, u).
\]

For $p \equiv 3 \pmod 4$, a metabolic matrix $A$ has $ (\rho_p(A), \disc_p(A)) = (0,1)$. Otherwise:
\[
(\rho_p(\langle 1\rangle), \disc_p(\langle 1\rangle)) = (1, 1), \qquad
(\rho_p(\langle 1, 1\rangle), \disc_p(\langle 1, 1\rangle)) = (0, u), \qquad
(\rho_p(\langle 1, 1, 1\rangle), \disc_p(\langle 1, 1, 1\rangle)) = (1, u).
\]
\end{proof}

The following result is elementary.
\begin{theorem} For a knot $K$ and for all primes $p$, $\rho_p(\partial_p(\calg(K)))$ equals the exponent of $p$ in the determinant $\det(K)$ taken modulo 2.
\end{theorem}
\begin{proof} The diagonalization process that is applied to $\calg_F^f$ does not change the exponent of $p$ in the determinant, modulo $2$. The parity of the number of entries in the diagonalization that are divisible by $p$ is precisely $\rho_p(\partial_p(\calg(K)))$. It is also the parity of the exponent of $p$ in the determinant.
\end{proof}


\section{Minkowski units and the classification of $\wq$}\label{sec-mink1} In his work concerning the classification of rational quadratic forms, Minkowski introduced invariants that are the basis of the knot invariants defined by Goeritz and called \textit{knot Minkowski units}, $c_p(K)$, defined below.

From our perspective, $c_p$ is a function on $\wq$ that factors through $\w(\F_p)$: using the identification $\F_p^\times/(\F_p^\times)^2 \cong \{\pm 1\}$ given by the Legendre symbol, $c_p = \disc_p \circ \partial_p$. In particular, $c_p(K) = \disc_p(\partial_p(\calg(K)))$.

We have seen that, via diagonalization, for any prime $p$, any nonsingular symmetric rational matrix $A$ defines a quadratic form over the integers that can be put in the form
\[f(x_1, \ldots, x_m) = \sum_{i=1}^{m-q} a_i x_{i}^2 + p\sum_{i=m-q+1}^m a_i x_i^2 \pmod {p^2},\]
where no $a_i$ is divisible by $p$. Then, for odd $p$,  we define
\[ c_p([A]) = \legg{ (-1)^{\lfloor \frac{q}{2} \rfloor} \prod_{i=m-q+1}^m a_i } {p} \in \{-1, 1\} .\]
This symbol is the \textit{Legendre symbol}. It equals 1 or $-1$ depending on whether the numerator is or is not  a square, modulo $p$. In our construction, $p$ does not divide the numerator. The function $c_p$ takes values in the multiplicative group $\{-1, 1\}$.

For a knot $K$,   the classical definition of the Minkowski unit is $c_p(K) = c_p([\calg_F(K)])$. Since $\calg(K)$ is built from $\calg_F(K)$ by adding or subtracting an identity block, this is the same as $c_p(\calg(K))$. The correspondence with $\disc_p(\partial_p(\calg(K)))$ is now apparent with the identification of $\F_p^\times / (\F_p^\times)^2$ with the two-element multiplicative group $\{-1 , 1\}$.

\subsection{The classification} If, for two classes $[A]$ and $[B]$ in $\wq$, we have $c_p([A]) = c_p([B])$ for all odd $p$ and $\rho_p(\partial_p([A])) = \rho_p(\partial_p([B]))$ for all $p$, then by Theorem~\ref{thmbiject}, $\partial_p([A]) = \partial_p([B])$ for all $p$, so their difference is in the image of $\wz$. Thus, if they also have the same signature, they represent the same class in $\wq$.

\begin{theorem} The class $\calg(K) \in \wq$ is completely determined by $\sigma(K)$, the exponents modulo 2 of the primes in $\det(K)$, and the values $c_p(K)$ for odd primes $p$ dividing $\det(K)$.
\end{theorem}

Note that the parity of the exponent of each prime $p$ is determined by the discriminant. This theorem could be phrased in terms of discriminants instead of determinants.  The restriction to primes dividing $\det(K)$ is discussed in the next section.


\section{Primes that do not divide $\det(K)$}\label{sec-primes} We have the following.
\begin{theorem} If $p$ is a prime that does not divide $\det(K)$, then $\partial_p(\calg(K)) = 0$.
\end{theorem}
\begin{proof} Since $p \nmid \det(K)$, it has even exponent in $\det(K)$ and   $\rho_p\bigl(\partial_p(\calg(K))\bigr) = 0$. For $p= 2$, this determines $\partial_2(\calg(K)) = 0$. Thus, we assume that $p$ is odd. 

The matrix $\calg_F(K)$ can be diagonalized over $\Q$ without changing the determinant. (In our diagonalization arguments, multiplying rows and columns by rationals was a final step to change the entries of the diagonalization to be integers.) We show in the following lemma that this rational diagonalization can be achieved so that no denominator is divisible by $p$. Thus, since $p$ does not divide the determinant, $p$ does not divide any numerator. The result now follows from the algorithmic definition of $\partial_p$.
\end{proof}
\begin{lemma} If $p$ is odd and does not divide the determinant of the square symmetric matrix $A$, then $A$ can be diagonalized as $D= U A U^{\textsf{T}}$, where $U$ is a nonsingular rational matrix with determinant prime to $p$ and no denominator in $D$ is divisible by $p$.
\end{lemma}
\begin{proof} This is a general fact about local rings in which 2 is a unit; see~\cite[Corollary I.3.4]{MR506372}. The proof in the case of $\Z$ is simple enough that we outline it here: the idea is simply to clear denominators one diagonal entry at a time, taking care that no factor of $p$ is introduced along the way.

If some diagonal entry is not divisible by $p$, then it can be used to clear out a row and column, introducing denominators that are not divisible by $p$. If $d$ is the l.c.m.~of the denominators, then $1/d$ can be factored out to leave an integer matrix, and it remains to diagonalize a smaller matrix.

If all diagonal entries are divisible by $p$, then, since the determinant is not divisible by $p$, some off-diagonal entry is not divisible by $p$. By swapping rows and columns, we can assume the upper-left $2 \times 2$ block is of the form
\[
\begin{pmatrix} 
pa & b \\
b & pc \\
\end{pmatrix},
\]
where $b$ is not divisible by $p$. Adding the second row to the first and the second column to the first results in
a matrix with upper-left block
\[ \begin{pmatrix} 
pa + pc + 2b & b + pc\\
b + pc & pc \\
\end{pmatrix}.
\]
Since $p \ne 2$, $2b$ is not divisible by $p$, and hence the upper-left diagonal entry $pa + pc + 2b$ is not divisible by $p$. The previous argument can now be applied.
\end{proof}


\section{Computational results} \label{sec-comps} Here we summarize results of computations for large families of examples.  A Python program to compute Minkowski units of knots is available at~\cite{LivingstonGitHubMink}. All computations below use a symmetric fraction-free variant of the easily implemented Bareiss algorithm, which keeps every intermediate matrix entry an integer throughout the diagonalization; see Appendix~\ref{sec-bareiss} for the algorithm, a worked example, and a discussion of its correctness.

\subsection{Tabulating low-crossing prime knots} Tabulations of Minkowski units of prime knots through 9 crossings were published by Reidemeister~\cite{MR717222, reidemeister_knotentheorie}; two errors, for $9_{10}$ and $9_{33}$, were identified by Shinohara~\cite{shinohara_mink}. The computation for all 12,965 prime knots of at most 13 crossings and their mirror images took about 6 seconds on an iMac with an M1 processor.

The values of the Minkowski units are now posted on KnotInfo~\cite{knotinfo}.

\subsection{Chirality.} Of prime knots with at most 13 crossings, 9,505 have nonzero signature, implying that they are not amphicheiral: $K$ does not equal its mirror, independent of string orientation. That leaves 3,460 with chirality undetermined by signature. Minkowski units prove that 1,069 of those knots are not amphicheiral by finding a $p$ for which $c_p(K) \ne c_p(-K)$.

\subsection{Prime knots with 19 or fewer crossings}
As discussed in the introduction, in their search for slice knots among prime knots with at most 19 crossings, Dunfield and Gong~\cite{2025arXiv251221825D} found 3,869,541 \textit{plausibly slice knots}, having trivial signature and satisfying the Fox--Milnor condition on the Alexander polynomial. Our Python program computed the Witt class invariants and Minkowski units for the almost 3.9 million plausibly slice examples in under an hour. It found 413 that have nontrivial Minkowski units. Of those, 368 were detected by $c_3$, another 44 by $c_5$, and 1 by $c_7$. The first example is $15a_{77828}$.

The number of examples, 413, is small. However, even one example points to something nontrivial. The Fox--Milnor criterion is a consequence of duality on the infinite cyclic cover of the knot, a noncompact manifold. The Minkowski units are invariants of the 2-fold branched cover of the knot, and their triviality for slice knots is a reflection of classical Poincar\'e duality. The fact that the 2-fold cover is built from a quotient of the infinite cyclic cover might lead one to conjecture that the Fox--Milnor condition is strictly stronger than Minkowski units for detecting nonslice knots. Counterexamples can be found for low-crossing-number knots: $10_{98}$ and $11n_{72}$ are  examples with fewer than 12 crossings; both satisfy the Fox--Milnor criteria but have nonzero signature and are not plausibly slice.

\subsection{Effectiveness of Minkowski units} The results for the plausibly slice list, where only 413 of almost 3.9 million knots were caught, might seem discouraging. However, let $K$ be any knot with 0 signature and with $\det(K)$ having a prime factor $p$ where $p\equiv 3 \pmod 4$ and $p$ has odd exponent in $\det(K)$. Then $2K$ is plausibly slice and has $c_p(2K) \ne 1$. For prime knots $K$ of at most 13 crossings, there are 3,460 with signature 0, and thus, for each of these, $2K$ is plausibly slice: Minkowski units prove that, for 1,069 of them, $2K$ is  not slice.  This also implies that $K$  does not have order 2 in $\calc$; the argument is the same as used  to consider chirality above.


\appendix

\section{The topological perspective: linking forms}\label{sec-link}
This appendix is included for readers who find it more natural to think about the maps $\partial_p$ in terms of linking forms on $3$-manifolds than in terms of the purely algebraic second-residue maps of Section~\ref{sec-ms}. Here we present a quick summary of linking forms. The model is the linking form defined on $H_1(M^3)$, where $M^3$ is a rational homology 3-sphere.

Let $G$ be a finite abelian group. Here are basic definitions and facts related to linking forms on $G$.
\begin{itemize}
\item A \textit{linking form} on $G$ is a nonsingular symmetric pairing $\beta \co G \times G \to \Q/\Z$. Nonsingularity means that the function $x \mapsto \beta(x, \cdot)$ is an isomorphism from $G$ to $\hom(G, \Q/\Z)$.

\item A linking form $(G, \beta)$ is called \textit{metabolic} if there is a subgroup $H \subset G$ for which $H^\perp = H$. This is equivalent to the condition that $\beta$ is identically 0 on $H$ and $|H|^2 = |G|$.

\item The Witt group of linking forms is denoted $\w( \Q/\Z)$. Linking forms $(G_1, \beta_1)$ and $(G_2, \beta_2)$ are Witt-equivalent if $(G_1, \beta_1) \oplus (G_2, -\beta_2)$ is metabolic.

\item Finite abelian groups split into primary summands of order $p^k$ for primes $p$. This induces a direct sum decomposition
\[\w(\Q/\Z) = \bigoplus_p \w_p(\Q/\Z),\]
where $\w_p$ denotes the Witt group of linking forms on $p$-torsion abelian groups.

\end{itemize}

\subsection{D\'evissage: reducing to \texorpdfstring{$(\Z/p\Z)^k$}{(Z/pZ)k}} Here we explain how the reduction method called \textit{d\'evissage}
proves the following result.

\begin{theorem} Every class in $\w_p( \Q/\Z)$ is represented by a linking form on $(\Z/p\Z)^k$.
\end{theorem}
\begin{proof}
Suppose $G \cong \bigoplus_{i=1}^n \Zn{p^{k_i}}$ for some nondecreasing sequence of $k_i$ with $k_n > 1$. Let $g$ be a generator of the last summand, let $h = p^{k_n-1}g$, an element of order $p$, and set $H = \langle h \rangle$. Notice that $\beta(p^{k_n-1}g, p^{k_n-1}g) = \beta(p^{2(k_n-1)}g, g) = 0$, since $2(k_n - 1) \ge k_n$ and multiplication by $p^{k_n}$ annihilates $G$.

The pairing $x \mapsto \beta(h, x)$ is a homomorphism from $G$ to $\Z/p\Z$, and, since the form is nonsingular, it is a surjection. Thus, $|H^\perp| = |G|/p$.

The linking form $\beta$ induces a linking form $\overline{\beta}$ on $H^\perp/H$. The proof is concluded by showing that
\[ (G, \beta) \oplus (H^\perp/H, -\overline{\beta})\] is metabolic. The metabolizer is given by the diagonal $\{ (x, \overline{x}) \ \big| \ x \in H^\perp\}$.

The proof is completed using induction on the order of $G$.
\end{proof}

\subsection{Linking forms and Witt groups on \texorpdfstring{$\F_p$}{Fp}} We now have that every Witt class in $\w(\Q/\Z)$ is represented by a direct sum of $\Q/\Z$-valued linking forms on $(\Z/p\Z)^k$ for some finite set of primes $p$, with $k$ depending on $p$. The values of the linking form on each summand are of order $p$ in $\Q/\Z$, and thus the summands can be viewed as taking values in $\tfrac{1}{p}\Z/\Z   \subset \Q/\Z$ and there is an  identification $\tfrac{1}{p}\Z/\Z \cong \Z/p\Z$.   This sets up the following isomorphism, the proof of which is not included. 

\begin{theorem} \label{thmqz}There is an isomorphism $\w(\Q/\Z) \cong \oplus_p \wfp$.
\end{theorem}

\subsection{From \texorpdfstring{$\wq$}{W(Q)} to linking forms} From the topological perspective, one has that $\calg_F(K)$ is the intersection form of the 2-fold branched cover of $B^4$ over $F$. Then it can be shown that $\calg_F(K)$ is a presentation matrix for $H_1(M^3(K))$, where $M^3(K)$ is the 2-fold branched cover of $S^3$ over $K$, and that, modulo sign conventions, $-\calg_F(K)^{-1}$ presents the linking form on $H_1(M^3(K))$. The details are presented in~\cite{MR500905}.

Ostensibly, this points towards the construction of a map $\wq \to    \w(\Q/\Z)$ which, via Theorem~\ref{thmqz}, would lead to a map  $\wq \to \bigoplus_p  \w(\F_p)$. In fact, such an approach works and the map can be identified with the direct sum $\bigoplus_p \partial_p$ of the Milnor--Scharlau sequence up to sign. Along the way,  the construction requires choosing an integral representative for a class in $\wq$; the lattice formulation below makes that choice explicit and shows the result is independent of it.  Here is a summary discussion. Details are presented in~\cite{MR770063}.

Suppose that $A$ is a rational matrix representing a class in $\wq$. We can view $A$ as defining a symmetric $\Q$-valued form $\beta$ on $\Q^n$ for some $n$. Then $\Q^n$ contains a $\Z$-lattice $L$ on which the form takes integer values. (This corresponds to finding a matrix representative of $[A]$ with integer entries.) Let \[L^\sharp = \{ x \in \Q^n \ \big| \ \beta(x, l) \in \Z \text{ for all } l \in L\}.\]

One then checks that $G = L^\sharp / L$ is a finite abelian group and that $\beta$ induces a $\Q/\Z$-valued linking form on $G$.
The most difficult step in proving that this induces a homomorphism $\wq \to \bigoplus_p \wfp$  is proving that it is independent of $L$. The idea is that, given two options $L_1$ and $L_2$, one works with the intersection $L' = L_1 \cap L_2$. Thus, one only has to check that the image does not change upon restriction from $L$ to $L'$.

Another step in showing that this construction aligns with the Milnor--Scharlau short exact sequence is proving that it vanishes on the image of $\w(\Z)$. Suppose that $A$ is an integer matrix with determinant $\pm1$. Then the lattice $L$ can be taken to be $\Z^n \subset \Q^n$. We see that $L^\sharp = L$ as follows. Suppose that $l^\textsf{T} A x \in \Z$ for all $l$. This implies that $A x = v \in \Z^n$, and hence $x = A^{-1}v \in L$.


\section{The $p$-adic perspective}\label{sec-padic}
Literature concerning the theory of $\wq$ is often placed in the realm of $p$-adic number theory, and readers who already think in those terms may find it to be the most natural account of everything in Sections~\ref{sec-ms}--\ref{sec-primes}; in a sense, it is the culmination of the prime-by-prime approach visible in the work we have described. Here we give a brief summary. Throughout, all statements in which a prime $p$ appears   are intended for $p$ odd; the case $p = 2$ requires separate care and is not treated here.

\subsection{The definition of $p$-adic integers} Given a prime $p$, any nonnegative integer $n$ can be expanded uniquely in terms of powers of $p$. For instance, letting $p = 3$, we have $46 = 1\cdot 3^0 + 0\cdot 3 + 2\cdot 3^2 + 1\cdot 3^3$. In general, given $n \ge 0$ and a prime $p$,
\[ n = \sum_{i=0}^\infty a_i p^i,\]
where $0\le a_i <p$ and $a_i = 0$ for all sufficiently large $i$.

The operations of addition and multiplication on the nonnegative integers correspond to formal operations on such series (addition and multiplication of power series, with carrying). Dropping the requirement that only finitely many $a_i$ be nonzero yields a larger ring.
\begin{definition} The set of $p$-adic integers $\Z_p$ is the set of formal series $n = \sum_{i=0}^\infty a_i p^i$ with $0\le a_i < p$ for all $i$.
\end{definition}

\begin{theorem} The set $\Z_p$ forms a ring under the formal operations of addition and multiplication. The units in $\Z_p$ are the elements for which $a_0 \ne 0$. The nonzero ideals of $\Z_p$ are precisely the principal ideals $\left< p^k \right>$ for $k \ge 0$; in particular, $\left<p \right>$ is the unique maximal ideal, and $\Z_p / \left<p \right> \cong \F_p$.
\end{theorem}

The proof is  simple and is left to the reader, but two examples should provide   guidance. With $p = 3$,
\[ -2 = 1 + 2\cdot 3^1 + 2 \cdot 3^2 + 2 \cdot 3^3 + \cdots\]
and
\[ 2^{-1} = 2 + 1\cdot 3^1 + 1 \cdot 3^2 + 1 \cdot 3^3 + \cdots.\]
The reader may check each by multiplying out the defining relation: adding $2$ to the first series produces 0;  doubling the second produces the series $1 + 0\cdot 3 + 0\cdot 3^2 + \cdots$.  

\subsection*{Heuristic} Knowing the coefficients of the $p$-adic expansion of an element of $\Z_p$ is the same as knowing its value modulo $p^k$ for every $k$. Concretely, reduction modulo $p^k$ identifies $\Z_p / \left< p^k \right>$ with $\Z/ p^k\Z$, and under this identification the map
\[\Z_p / \left< p^{k+1} \right> \to \Z_p / \left< p^k \right>\]
becomes the natural quotient map $\Z/ p^{k+1}\Z \to \Z/ p^k\Z$. Passing to the limit of this tower identifies $\Z_p$ with the inverse limit $\varprojlim_k \Z/p^k\Z$.

\subsection{The definition of $p$-adic rationals} Every nonzero element of $\Z_p$ can be written uniquely as $p^k a$, where $a$ is a unit and $k \ge 0$. Passing to the quotient field removes the restriction on $k$: every nonzero element there is again of the form $p^k a$ with $a$ a unit, but now $k \in \Z$ may be negative. This quotient field, called the field of \textit{$p$-adic rationals} and denoted $\Q_p$, consists of the formal sums $\sum_{i=n}^\infty a_i p^i$ with $0 \le a_i <p$ for all $i$, where $n \in \Z$ may be negative. 

There is an explicit description of the inclusion $\Q \subset \Q_p$. Any nonzero rational number $x$ can be written as $p^k \frac{a}{b}$, where $a$ and $b$ are integers not divisible by $p$ and hence are units in $\Z_p$. Thus, $x = p^k u$ with $u = a/b$ a unit in $\Z_p$, and this exhibits $x$ as an element of $\Q_p$.

\subsection{Valuations and completions} We will not use the viewpoint of $\Q_p$ as the topological closure of $\Q$ under a metric, but include it here for completeness.

There is a \textit{valuation} $\nu$ on $\Q_p$ defined as follows. We set $\nu(0) = \infty$, and, if $a_m \ne 0$, then
\[ \nu( a_mp^m + a_{m+1}p^{m+1}+ a_{m+2}p^{m+2} + \cdots ) = m. \]
This satisfies $\nu(xy) = \nu(x) + \nu(y) $ and $\nu(x + y) \ge \min(\nu(x) , \nu(y))$.
On $\Q$, one can define $\nu( p^k \frac{a}{b} )= k$ when $a$ and $b$ are relatively prime to $p$; here $k$ may be negative. The two definitions agree under $\Q \subset \Q_p$.

We want a norm on $\Z_p$ and $\Q_p$ under which elements that are highly divisible by $p$ are small. This is achieved by the $p$-adic norm $\big| x \big|_p= p^{-\nu(x)}$ and its associated metric $d(x,y) = p^{-\nu(x -y)}$, which is well-defined on $\Z$, $\Q$, $\Z_p$, and $\Q_p$.

\begin{theorem} The topological completion of $\Z$ under the $p$-adic norm is $\Z_p$, and the completion of $\Q$ is the $p$-adic field $\Q_p$.
\end{theorem}

\begin{remark} Ostrowski's Theorem states that, up to equivalence, every nontrivial absolute value on $\Q$
is either the usual Archimedean (Euclidean) absolute value, whose completion is $\R$, or one of the $p$-adic absolute values, whose completions are the fields $\Q_p$; for details, see~\cite{MR754003}.
\end{remark}

\subsection{The Witt group of $\Q_p$} We restrict to the case of $p$ odd.

An elementary exercise (this is where $p \ne 2$ is used) shows that a unit $u \in   \Z_p$ is a square if and only if its reduction $\overline{u} \in \F_p$ is a square. (This is Hensel's Lemma.) It follows that every nonsingular symmetric matrix over $\Q_p$ is congruent to a diagonal form
\[ \left< a_1, \ldots , a_m \right> \oplus p \left< b_1, \ldots, b_n \right>, \]
in which each $a_i$ and $b_i$ is a unit of $\Z_p$. Moreover, since a unit is determined modulo squares by its reduction in $\F_p^\times/(\F_p^\times)^2$, we may take each $a_i$ and $b_i$ to be either $1$ or a fixed nonsquare $u$, exactly as in the analysis of $\w(\F_p)$ in Section~\ref{sec-wfp}.

As in the case of $\Q$, this diagonalization leads to a pair of maps $\partial^0$ and $\partial^1$, recording the unit part $\left< a_1, \ldots, a_m\right>$ and the part divisible by $p$,  $\left< b_1, \ldots, b_n\right>$, respectively:
\[ \w(\Q_p) \xrightarrow{\ \partial^0 \oplus \partial^1\ } \w(\Z_p ) \oplus \w(\Z_p).\]
For $p$ odd, this is an isomorphism. 
Reduction of entries modulo $p$ gives, in turn, a surjection $\w(\Z_p) \to \w(\F_p)$, which is again an isomorphism; here the one nontrivial step is the lifting of a metabolizer from $\F_p$ back to $\Z_p$. Combining these identifications gives $\w(\Q_p) \cong \w(\F_p) \oplus \w(\F_p)$.   We have that $\partial_p$ of Section~\ref{sec-ms} is the composite
$\wq \to \w(\Q_p) \xrightarrow{\partial^1} \w(\Z_p) \to \w(\F_p)$.

\subsection{The Milnor--Scharlau sequence} From this $p$-adic viewpoint, the heart of the exactness of the Milnor--Scharlau sequence is a local--global principle: if, for all $p$, a class in $\wq$ has image in $\w(\Q_p)$ that is in the image of  $\w(\Z_p)$ (equivalently, if the second-residue maps $\partial_p$ of Section~\ref{sec-ms} all vanish on it),  then it lifts to $\w(\Z)$. This  quickly leads to the exactness at $\wq$ in
\[
0 \xrightarrow{\hskip.2in} \w(\Z) \xrightarrow{\hskip.2in} \wq \xrightarrow{\ \oplus \partial_p\ } \oplus_p \w(\F_p)\xrightarrow{\hskip.2in} 0.
\]

\section{The Bareiss algorithm}\label{sec-bareiss}
This appendix is more computational than conceptual: the algorithm itself is elementary and, as the worked example below shows, short enough to implement directly, even though the proof that it behaves as claimed is a little more subtle. A reader who wants only to use the method can go straight to the statement of the algorithm and the example.

There is a standard elementary   algorithm for diagonalizing a nonsingular symmetric rational matrix. It is basically the standard Gauss--Jordan algorithm modified to maintain symmetry. However, when running this algorithm,  there can be a significant slowdown related to an explosion in the size of entries and the need to perform the Euclidean algorithm at every step to reduce fractions.

In the case that one starts with an integer matrix $A$, there is a remarkable algorithm developed by Bareiss that keeps the computation within the integers until the last step. This algorithm is built into many, but not all, mathematical software packages.

\subsection{Arranging that pivots are nonzero}
To simplify the presentation of the main algorithm, we isolate the step that ensures that the pivot (the upper-left entry of the matrix) is nonzero. The proof is completely elementary.

\begin{lemma} Suppose that $A$ is a nonsingular symmetric integer matrix and $A_{1,1} = 0$. A single symmetric pair of elementary operations converts $A$ into an integer matrix with nonzero $(1,1)$-entry.
\end{lemma}
\begin{proof} If $A_{i,i} \ne 0$ for some $i$, then a single swap of row $i$ and column $i$ with the first row and column has the desired effect. If $A_{i,i} = 0$ for all $i$, then nonsingularity implies that $A_{i,1} \ne 0$ for some $i$; adding row $i$ to row $1$ and then column $i$ to column $1$ results in a matrix with $(1,1)$-entry having value $2A_{i, 1} \ne 0$.
\end{proof}

\subsection{The Bareiss algorithm}
The algorithm begins with $A$, indexed from $1$ to $n$, and constructs a sequence of integers $\delta^{(i)}$ and symmetric nonsingular integer matrices $B^{(i)}$. For each $k$, the matrix $B^{(k)}$ is the block sum of a diagonal matrix with diagonal entries
$\delta^{(1)},\ldots,\delta^{(k)}$
and a square matrix of dimension $n-k$.

\begin{enumerate}
\item Set $\delta^{(0)}=1$ and $B^{(0)}=A$.

\item For $1\leq k\leq n$, first consider the trailing block of
$B^{(k-1)}$ indexed by $k,\ldots,n$. If
$B_{k,k}^{(k-1)}=0$, apply the preceding lemma to this trailing block,
leaving the first $k-1$ rows and columns unchanged, so that
$B_{k,k}^{(k-1)}\neq 0$.

Set
\[
\delta^{(k)}=B_{k,k}^{(k-1)}.
\]
Retain the previously constructed diagonal block, set
\[
B_{k,j}^{(k)}=B_{j,k}^{(k)}=0
\qquad\text{for }j>k,
\]
and, for $i,j>k$, define
\[
B_{i,j}^{(k)}
=
\frac{
\delta^{(k)}B_{i,j}^{(k-1)}
-
B_{i,k}^{(k-1)}B_{k,j}^{(k-1)}
}{
\delta^{(k-1)}
}.
\]

\item The resulting rational diagonal form of $A$ has diagonal entries
\[
\frac{\delta^{(1)}}{\delta^{(0)}},
\frac{\delta^{(2)}}{\delta^{(1)}},
\ldots,
\frac{\delta^{(n)}}{\delta^{(n-1)}}.
\]
\end{enumerate}

\noindent{\textbf{Note 1.}} The diagonal matrix  $\left< \frac{\delta^{(1)}}{\delta^{(0)}}, \ldots, \frac{\delta^{(n)}}{\delta^{(n-1)}}\right>$ is congruent over $\Q$ to the integer diagonal form \[\langle \delta^{(0)}\delta^{(1)}, \delta^{(1)}\delta^{(2)}, \ldots, \delta^{(n-1)}\delta^{(n)}\rangle,\] obtained by multiplying each entry by $(\delta^{(k-1)})^2$.

\smallskip
\noindent{\textbf{Note  2.}} The $k$th diagonal entry $\delta^{(k)}/\delta^{(k-1)}$ is negative exactly when $\delta^{(k-1)}$ and $\delta^{(k)}$ differ in sign; an elementary computation shows that  the signature is $n$ minus twice the number of sign changes in $\delta^{(0)}, \delta^{(1)}, \ldots, \delta^{(n)}$.

\subsection{Example} We run through the steps of an example.

\begin{enumerate}
\item We have $\delta^{(0)} = 1 $ and \[
A=
\begin{pmatrix}
2 & 1 & 3\\
1 & 4 & 2\\
3 & 2 & 7
\end{pmatrix}.
\]

\item For the first iteration, we set $\delta^{(1)} = 2$, the $(1,1)$-entry. In the following computations, we have put circles around entries that come from the lower block of $B^{(0)}$. The remaining integers that appear in the product entries ($1\cdot 1$, $1\cdot 3$, $3\cdot 1$, and $3\cdot 3$) have their values pulled from the top row of $B^{(0)}$. We compute the $B_{i,j}$ entries:\smallskip
\[
B_{2,2}^{(1)} = \frac{2\cdot \circled{4}-1\cdot 1}{1} = 7,
\hskip.3in
B_{2, 3}^{(1)} = \frac{2\cdot \circled{2}-1\cdot 3}{1} =
1, \]

\[B_{3,2}^{(1)} = \frac{2\cdot \circled{2}-3\cdot 1}{1} =
1, \hskip.3in
B _{3,3}^{(1)}
=
\frac{2\cdot \circled{7}-3\cdot 3}{1}
=
5.
\]
Thus,
\[
B^{(1)}
=
\begin{pmatrix}
2 & 0 & 0\\
0 & 7 & 1\\
0 & 1 & 5
\end{pmatrix}.
\]

\item For the next iteration, we have $\delta^{(2)} = 7$, the $(2,2)$-entry of $B^{(1)}$. We compute \medskip
\[
B_{3,3}^{(2)} = \frac{ 7 \cdot \circled{5} - 1 \cdot 1}{2 }
=
\frac{34}{2}
=
17.
\]
Thus,
\[
B^{(2)}
=
\begin{pmatrix}
2 & 0 & 0\\
0 & 7 & 0\\
0 & 0 & 17
\end{pmatrix}.
\]

\item The diagonalization is formed from successive quotients of the $\delta^{(i)}$:
\[
D=
\begin{pmatrix}
2 & 0 & 0\\
0 & \frac{7}{2} & 0\\
0 & 0 & \frac{17}{7}
\end{pmatrix}.
\]
\end{enumerate}
 
By Note~1, $D$ is congruent over $\Q$ to the integer diagonal form
$\langle 2, 14, 119\rangle = \langle 2,\ 7\cdot 2,\ 7\cdot 17\rangle$, so the computation of $\partial_p$ is now straightforward.
For $p = 7$, two entries are divisible by $7$, and $\partial_7([A]) = [\langle 2, 17\rangle] = [\langle 2, 3\rangle] \in \w(\F_7)$.
This class has even rank, and $c_7([A]) = \legg{(-1)^{1}\cdot 2\cdot 3}{7} = \legg{-6}{7} = \legg{1}{7} = 1$, so $\partial_7([A]) = 0$, as it must be, since $7 \nmid \det A = 17$.
For $p = 17$, one entry is divisible by $17$, and $\partial_{17}([A]) = [\langle 7\rangle] \in \w(\F_{17})$.
Since $7$ is not a square modulo $17$, we have $c_{17}([A]) = \legg{7}{17} = -1$, and $\partial_{17}([A]) \ne 0$.
\subsection{Comments about the Bareiss algorithm.}

There are two aspects to proving that the Bareiss algorithm does what is claimed. The first is that the resulting matrix is a diagonalization. This is not too complicated. When no pivot adjustment is required, the quantities  $\delta^{(k)}$  are the determinants of the upper-left $k \times k$ blocks, and the diagonal entries are their successive quotients. The same argument applies after the symmetric elementary operations used to arrange nonzero pivots.

What is entirely unexpected is that the entries are integers. This is much more subtle and will not be pursued in detail here. An essential ingredient, which is used in an inductive argument, is the \textit{Desnanot--Jacobi Identity}: for a square matrix $M$,
\[ \det(M)\det(M_{\widehat{r,s}, \widehat{c,d}}) = \det(M_{\widehat{r}, \widehat{c}})\det(M_{\widehat{s}, \widehat{d}}) - \det(M_{\widehat{r}, \widehat{d}})\det(M_{\widehat{s}, \widehat{c}}).\]
Readers are referred to~\cite{MR226829,MR1228206,Middeke_2020} for more details.

\bibliographystyle{amsplain}
\bibliography{../../../../BibTexComplete}

\end{document}